\documentclass[11pt]{article}
\usepackage[scale=0.8]{geometry}
\usepackage[T1]{fontenc}
\usepackage{lmodern}
\usepackage[american]{babel}
\usepackage{amssymb,amsmath,amsthm,bm}
\usepackage{amsfonts,latexsym}
\usepackage{lineno}
\usepackage{enumitem}
\setlist[enumerate]{label=\textup{(\arabic*)},nosep}
\usepackage{indentfirst}
\usepackage{mathtools}
\usepackage{microtype}
\usepackage{needspace}
\usepackage[
pdfauthor={Yuping Gao, Songling Shan},
pdftitle={Equitable tree coloring of graphs},
pdfstartview=XYZ,
bookmarks=true,
colorlinks=true,
linkcolor=blue,
urlcolor=blue,
citecolor=blue,
linktocpage=true,
hyperindex=true
]{hyperref}

\newenvironment{proofclaim}[1][Proof of claim]
{\begin{proof}[#1]}
	{\end{proof}}

\theoremstyle{plain}
\newtheorem{thm}{Theorem}[section]

\newtheorem{lem}[thm]{Lemma}

\newtheorem{conj}[thm]{Conjecture}
\newtheorem{claim}[thm]{Claim}

\numberwithin{equation}{section}

\newcommand{\ceil}[1]{\lceil #1 \rceil}

\begin{document}
	\title{Equitable tree coloring of graphs II}
	\author{Yuping Gao\footnote{School of Mathematics and Statistics, Lanzhou University, Lanzhou 730000, China.
}
		\qquad
		Songling Shan\footnote{Department of Mathematics and Statistics, Auburn University, Auburn, AL 36849, USA.
		}
	}
	\date{}
	\maketitle
	
	\begin{abstract}
		Let $k \ge 1$ be an integer and let $G$ be a simple graph with maximum degree $\Delta$.
		A \emph{$k$-coloring} of $G$ assigns to each vertex a color from $\{1,2,\ldots,k\}$.
		It is \emph{proper} if adjacent vertices receive distinct colors, and \emph{equitable}
		if the sizes of any two color classes differ by at most one. The Hajnal--Szemer\'edi
		theorem states that $G$ admits a proper equitable $k$-coloring whenever $k \ge \Delta+1$.
		We relax properness to the requirement that every color class induces a forest, and prove
		that under this weaker condition the required number of colors halves: $G$ admits an equitable
		$k$-coloring in which every color class induces a forest whenever $k \ge (\Delta+1)/2$.
		This bound is best possible, and it confirms a conjecture of Wu, Zhang, and Li from 2013.
		
		\medskip
		\noindent\textbf{Keywords:} Equitable coloring; vertex arboricity;
		tree coloring; induced forest.
	\end{abstract}
	
	\section{Introduction}\label{sec:introduction}
	
	All graphs considered are finite and simple. For integers $p,q$, let
	$[p,q]=\{i\in\mathbb{Z}\colon p\le i\le q\}$. Let $k\ge1$ be an integer and let $G$ be a graph.
	A \emph{$k$-coloring} of $G$ is an assignment of colors from $[1,k]$ to the vertices of $G$.
	For each of the $k$ colors, its assigned vertices form a
	\emph{color class}; empty classes are allowed.
	A coloring is \emph{proper} if adjacent vertices receive distinct colors, and \emph{equitable} if the sizes of any two color classes differ by at most one.
	The Hajnal--Szemer\'edi theorem~\cite{HS1970} states that every graph $G$ has a proper equitable $k$-coloring whenever $k\ge\Delta(G)+1$.
	
	A \emph{tree $k$-coloring} of $G$ is a $k$-coloring in which each color class induces a forest, and an \emph{equitable tree $k$-coloring} is a tree $k$-coloring that is equitable. The minimum $k$ for which $G$ has a tree $k$-coloring is the \emph{vertex arboricity} of $G$, introduced by Chartrand, Kronk, and Wall~\cite{CKW1968}. Without the equitability requirement, a tree $k$-coloring exists whenever $k\ge(\Delta(G)+1)/2$: Lov\'asz~\cite{L1966} proved that if nonnegative integers $d_1,\ldots,d_k$ satisfy $d_1+\cdots+d_k\ge\Delta(G)-k+1$, then $V(G)$ can be partitioned into sets $V_1,\ldots,V_k$ with $\Delta(G[V_i])\le d_i$, and for $d_1=\cdots=d_k=1$ every $G[V_i]$ is a forest.
	Wu, Zhang, and Li~\cite{WZL2013} introduced equitable tree coloring and proposed the following conjecture.
	
	\begin{conj}[Wu, Zhang, and Li~\cite{WZL2013}]\label{conj:tree}
		Every graph $G$ has an equitable tree $k$-coloring for every integer $k\ge(\Delta(G)+1)/2$.
	\end{conj}
	
	Several partial results support Conjecture~\ref{conj:tree}.
	Zhang and Wu~\cite{ZW2014} proved that an equitable tree
	$\ceil{(\Delta(G)+1)/2}$-coloring exists when
	$\Delta(G)\ge |V(G)|/2$. Chen, Gao, Shan, Wang, and Wu~\cite{CGSWW2016}
	proved the conjecture for all $5$-degenerate graphs, and Zhang, Niu,
	Li, and Li~\cite{ZNLL2021} proved it for
	$d$-degenerate graphs $G$ with $\Delta(G)\ge9.818d$.
	Chen, Liu, and Zhang~\cite{CLZ2025} verified the conjecture
	when $\Delta(G)\le6$. For general graphs of sufficiently large
	order, Gao, Lo, and Shan~\cite{GLS} proved that every $n$-vertex
	graph with maximum degree at most $\Delta$ has an equitable
	tree $k$-coloring if $n\ge3\Delta^4$ and $k\ge(\Delta+2)/2$.
	This gives the conjectured number of colors when $\Delta$ is
	even and one additional color when $\Delta$ is odd.
	
	In this paper, we confirm Conjecture~\ref{conj:tree}.
	
	\begin{thm}\label{thm:tree}
		Let $G$ be a graph with maximum degree $\Delta$. Then $G$ has an
		equitable tree $k$-coloring for every integer $k\ge(\Delta+1)/2$.
	\end{thm}
	
	The bound on $k$ is best possible: an induced forest in
	$K_{\Delta+1}$ has at most two vertices, so at least
	$\ceil{(\Delta+1)/2}$ colors are necessary even without
	equitability. We prove the following stronger statement, in which one
	vertex may have degree up to $2\Delta$.
	
	\begin{thm}\label{thm:main}
		Let $\Delta\ge0$ and $k\ge1$ be integers with
		$k\ge(\Delta+1)/2$. Let $G$ be a graph with maximum degree at most
		$2\Delta$ in which all but at most one vertex have degree at most
		$\Delta$. Then $G$ has an equitable tree $k$-coloring.
	\end{thm}
	
	Theorem~\ref{thm:tree} follows by taking $\Delta=\Delta(G)$ in
	Theorem~\ref{thm:main}.
	
	\medskip
	\noindent\textbf{Notation.} For a graph $G$, let
	$V(G)$ and $E(G)$ denote its vertex and edge sets, respectively, and let
	$e(G)=|E(G)|$. For $S\subseteq V(G)$, let $G[S]$ be the subgraph
	induced by $S$, and write $G-S=G[V(G)\setminus S]$ and
	$G-v=G-\{v\}$. The graph obtained by deleting an edge $uv$ is
	denoted by $G-uv$.
	For a vertex $v$, let $N_G(v)$ be its set of neighbors,
	$d_G(v)=|N_G(v)|$, and $\Delta(G)=\max_{v\in V(G)}d_G(v)$.
	We set $\Delta(G)=0$ when $V(G)=\emptyset$.
	For $S\subseteq V(G)$, let $N_G(v,S)=N_G(v)\cap S$ and
	$d_G(v,S)=|N_G(v,S)|$. For disjoint vertex sets $S,T$, let
	$e_G(S,T)$ be the number of edges with one endvertex in each set.
	For a digraph $D$ and disjoint subsets $S,T\subseteq V(D)$, let
	$E_D(S,T)$ be the set of arcs directed from $S$ to $T$.
	
	Section~\ref{sec:preliminaries} introduces admissible partial colorings
	and proves Lemma~\ref{lem:structural} on their structure.
	Section~\ref{sec:proof} proves Theorem~\ref{thm:main}.
	
	\section{Properties of an admissible partial coloring}\label{sec:preliminaries}
	
	In this section we study partial tree $k$-colorings with one uncolored
	vertex, under the assumption that no equitable tree $k$-coloring exists.
	Following Kierstead and Kostochka~\cite{KK2008} and
	Gao, Lo, and Shan~\cite{GLS}, we record the possible moves of vertices
	between color classes in a digraph, choose an extremal partial
	coloring, and prove Lemma~\ref{lem:structural} on the classes from
	which a smallest class can be reached.
	
	Let $k\ge1$ and $0\le\Delta\le 2k-1$ be integers, and let $G$ be a graph
	with a specified vertex $v_h$ such that $d_G(v_h)\le2\Delta$ and
	$d_G(v)\le\Delta$ for every $v\ne v_h$. Suppose that $G$ has no
	equitable tree $k$-coloring. A \emph{partial tree $k$-coloring} of $G$
	assigns colors from $[1,k]$ to a subset of $V(G)$ so that each color
	class induces a forest. Such a coloring is \emph{admissible} if exactly
	one vertex other than $v_h$ is uncolored, the class containing $v_h$ is
	a smallest class, and increasing the size of a smallest class by one
	makes the class sizes equitable. We assume for now that an admissible
	partial coloring exists; in Section~\ref{sec:proof} one is obtained
	from the induction on $e(G)$.
	
	For a color class $V$, let
	\[
	V^*=\{v\in V\colon d_G(v,V)\ge1\}
	\]
	be the set of nonisolated vertices of $G[V]$; we call $V^*$ the
	\emph{nonisolated part} of $V$. A vertex $x\notin V$ is \emph{movable}
	to $V$ if $G[V\cup\{x\}]$ is a forest, that is, if $x$ has at most one
	neighbor in each component of $G[V]$. In particular, $x$ is movable to
	$V$ whenever $d_G(x,V^*)\le1$.
	
	Define a digraph $\mathcal{D}$ whose vertices are the color classes,
	with an arc $VZ$ between distinct classes whenever some vertex of $V$
	is movable to $Z$; such a vertex is a \emph{representative} of the arc.
	A class of minimum size
	is a \emph{root}. A class is \emph{accessible} if it has a directed path
	to a root, where a path of length zero is allowed, and $\mathcal{A}$
	denotes the family of accessible classes. An accessible class $V$ is
	\emph{terminal} if every class in $\mathcal{A}\setminus\{V\}$ has a
	directed path to a root in $\mathcal{D}-V$.
	
	For a recoloring operation, an \emph{original representative} of an
	arc $VZ$ is a vertex belonging to $V$ and movable to $Z$ in the
	coloring immediately before the operation. Representatives are
	chosen before any vertex is moved; they are not vertices newly
	received by a class during the operation.
	If $V_0V_1\cdots V_s$ is a directed path of positive length, choose an original
	representative of each arc and move it to the next class,
	simultaneously. Each receiving class is obtained from its original
	forest by adding a movable vertex and deleting at most one original
	vertex, so it remains a forest. The size of $V_0$ decreases by one,
	the size of $V_s$ increases by one, and all other sizes are unchanged.
	If a vertex belonging to none of the path classes is movable to $V_0$
	and is also inserted there, then only $V_s$ gains a vertex. For a path of length zero,
	the operation consists only of this insertion. We always stop a path
	at its first root when using this operation to complete a coloring.
	
	Choose an admissible coloring $\varphi$ so that, successively,
	its minimum class size $m$ is maximum, its number  of accessible
	classes is maximum, and
	\[
	\Psi(\varphi)=\sum_{V\in\mathcal{A}}e(G[V])
	\]
	is minimum, where $\mathcal{A}$ is its family of accessible classes.
	Define
	\[
	A=\bigcup_{V\in\mathcal{A}}V,\qquad
	B=V(G)\setminus A,\qquad a=|\mathcal{A}|, \qquad b=k-a,
	\]
	so that $A$ is the set of vertices (colored or not) lying in accessible classes, $B$ is the set of the remaining vertices, and $b$ is the number of classes that are not accessible.
	The class containing $v_h$ is a root, so $v_h\in A$, and $B$ contains
	the uncolored vertex. When we compare $\varphi$ with a modified
	coloring, we call the classes of $\varphi$, and sets such as $V^*$
	defined from them, \emph{old}. Accessibility is always computed in the
	current coloring; when we say that an old accessible class remains
	accessible, we mean that the class obtained from it by the modification
	is accessible in the new coloring.
	
	By admissibility, every class has size $m$, $m+1$, or $m+2$, and if
	some class has size $m+2$, then the class containing $v_h$ is the only
	class of size $m$: by the definition,   increasing the size of a smallest class by one would make the coloring equitable.  Every accessible class has size at most $m+1$.
	Indeed, suppose that an accessible class has size $m+2$. Then the class
	containing $v_h$ is the unique root, and moving original
	representatives along a directed path from the larger class to this
	root gives an admissible partial coloring with minimum class size
	$m+1$; the vertex $v_h$ is not moved, since it lies in the last class of
	the path. This contradicts the choice of $m$. Every inaccessible class
	has size at least $m+1$, since every root is accessible. Hence
	\begin{align}\label{eq:sizes}
		m\le |V|\le m+1\quad(V\in\mathcal{A}),\qquad
		|B|\ge b(m+1)+1.
	\end{align}
	
	No vertex of $B$ is movable to an accessible class. Indeed, if a
	colored vertex of $B$ were movable to an accessible class, then its
	class would have an arc to an accessible class and would itself be
	accessible. If the uncolored vertex were movable to an accessible class
	$V$, then inserting it into $V$ and moving original representatives
	along a directed path from $V$ to a root would give an equitable tree
	$k$-coloring. Therefore
	\begin{align}\label{eq:B-core}
		d_G(x,V^*)\ge2\qquad \text{for all}\ x\in B\ \text{and}\ V\in\mathcal{A}.
	\end{align}
	Since there is a root, $a\ge1$. We also have $b\ge1$: if
	$b=0$, then by~\eqref{eq:B-core} the uncolored vertex, which is not
	$v_h$, would have at least $2k$ neighbors, contrary to
	$\Delta\le2k-1$. As $v_h\notin B$, \eqref{eq:B-core} and
	$\Delta\le2(a+b)-1$ give, for every $x\in B$,
	\begin{align}\label{eq:B-degree}
		d_G(x,B)
		=d_G(x)-\sum_{V\in\mathcal{A}}d_G(x,V)
		\le\Delta-2a\le2b-1.
	\end{align}
	
	For the remainder of this section, assume also that $G[B]-x$ has an
	equitable tree $b$-coloring for every $x\in B$. The old inaccessible
	classes contain $|B|-1$ vertices and their sizes differ by at most one,
	so every such coloring has the same multiset of class sizes as the old
	inaccessible classes. We shall repeatedly use the following
	\emph{completion observation}. Let $x\in B$, and suppose that
	$A\cup\{x\}$ is partitioned into $a$ sets, each inducing a forest, whose
	multiset of sizes is obtained from that of the old accessible classes
	by increasing one size equal to $m$ by one. Together with an equitable
	tree $b$-coloring of $G[B]-x$, this partition is an equitable tree
	$k$-coloring of $G$ by admissibility, a contradiction. The requirement
	that $v_h$ belong to a smallest class applies only to admissible partial
	colorings; it is not needed for the completed equitable coloring.
	
	The following lemma collects the properties of terminal classes used in
	Section~\ref{sec:proof}. Its proof follows the arguments of Gao, Lo, and
	Shan~\cite[Lemmas~2.3 and~2.4]{GLS} in the case $d=1$ of their results on colorings whose classes induce
	$d$-degenerate graphs, which is the case of forests. Their
	statements concern near-equitable colorings with a uniform degree bound
	and a different minimality condition, so we give the proof for
	admissible partial colorings, including the changes needed for the
	exceptional vertex $v_h$ and for the minimization of $\Psi$.
	
	\begin{lem}\label{lem:structural}
		With the notation and assumptions above, there are a family $\mathcal{T}\subseteq\mathcal{A}$, a class $U\in\mathcal{A}\setminus\mathcal{T}$, and a class $W\in\mathcal{T}$ such that, writing
		$t=|\mathcal{T}|$, the following hold.
		\begin{enumerate}[label=\textup{(\alph*)}]
			\item\label{it:terminal-size}
			$1\le t\le\min\{a-1,2b-1\}$, and the class containing $v_h$
			does not belong to $\mathcal{T}$.
			\item\label{it:terminal-exit}
			$E_{\mathcal{D}}(\mathcal{T}, \mathcal{A}\setminus(\mathcal{T}\cup\{U\}))=\emptyset$.
			\item\label{it:terminal-avoid}
			Every class in $\mathcal{A}\setminus\mathcal{T}$ has a directed
			path to a root that avoids all classes of $\mathcal{T}$.
			\item\label{it:terminal-delete}
			Every class of $\mathcal{T}$ is terminal.
			\item\label{it:choose-W}
			$d_G(u,V)\ge1$ for all $u\in W^*$ and $V\in\mathcal{T}$.
			\item\label{it:two-core}
			If $V\in\mathcal{T}$, $x\in B$, and $d_G(x,V^*)=2$, then neither
			vertex of $N_G(x,V^*)$ is movable to any class in
			$\mathcal{A}\setminus\{V\}$.
			\item\label{it:two-clique}
			For each $V\in\mathcal{T}$ and $v\in V$, the set
			$B(v)=\{x\in B\colon xv\in E(G),\ d_G(x,V)=2\}$ is a clique.
		\end{enumerate}
	\end{lem}
	
	\begin{proof}
		We first construct $\mathcal{T}$ and $U$. In $\mathcal{D}[\mathcal{A}]$,
		take all classes that have a directed path to the root containing $v_h$,
		remove this group, and repeat with a root among the remaining classes in
		the digraph induced by them. A directed path from a remaining class to a
		root cannot enter an earlier group, since otherwise that class would
		belong to the earlier group. Hence every remaining class can reach a
		remaining root, and this process partitions $\mathcal{A}$ into groups.
		Every class in a group has a directed path to the chosen root of its
		group within that group, and for the same reason no arc goes from a
		class of a later group to a class of an earlier group. Let $\mathcal{H}$
		be the last group, and let $R_0$ be its chosen root.
		
		We claim that $|\mathcal{H}|\ge2$. Suppose that $\mathcal{H}=\{R_0\}$ and
		let $s=|R_0^*|$. Since $B$ contains the uncolored vertex,
		\eqref{eq:B-core} gives $s\ge2$. Since $\mathcal{H}=\{R_0\}$ is the last group, $R_0$ has no arc to
		any other accessible class, so each vertex of $R_0^*$ has at least two neighbors in
		each of the other $a-1$ accessible classes and at least one in $R_0$.
		Also, $e_G(R_0^*,B)\ge2|B|$ by~\eqref{eq:B-core}.
		Using $s\le|R_0|=m$, \eqref{eq:sizes}, and
		$\Delta\le2a+2b-1$, we obtain
		\begin{align*}
			\sum_{v\in R_0^*}d_G(v)
			&\ge (2a-1)s+2|B|\\
			&\ge (2a-1)s+2b(m+1)+2\\
			&\ge (2a+2b-1)s+2b+2\ge\Delta s+2b+2.
		\end{align*}
		If $v_h\notin R_0$, the sum is at most $\Delta s$. If $v_h\in R_0$,
		then the first and last groups coincide, so $a=1$ and $b=k-1$. In this
		case the sum is at most $\Delta s+\Delta$, whereas $2b+2=2k>\Delta$.
		Both cases give a contradiction.
		
		For a class $U\in\mathcal{H}$, consider the classes of
		$\mathcal{H}\setminus\{U\}$ that cannot reach $R_0$ in
		$\mathcal{D}[\mathcal{H}]-U$. Choose $U$ so that this set is nonempty and
		has minimum size, and call it $\mathcal{T}$. Such a choice exists, since
		for $U=R_0$ the set is $\mathcal{H}\setminus\{R_0\}\ne\emptyset$. Then
		$1\le t\le|\mathcal{H}|-1\le a-1$. Moreover, $R_0\notin\mathcal{T}$: if
		$U\ne R_0$, then $R_0$ reaches itself by a path of length zero. If the
		class containing $v_h$ belongs to $\mathcal{H}$, then $\mathcal{H}$ is the
		first group and that class is $R_0$; thus that class does not belong to
		$\mathcal{T}$. This proves the assertions in~\ref{it:terminal-size}
		except $t\le2b-1$, which we prove at the end.
		
		There is no arc from $\mathcal{T}$ into an earlier group. An arc from
		$\mathcal{T}$ to $\mathcal{H}\setminus(\mathcal{T}\cup\{U\})$ would give a
		path to $R_0$ avoiding $U$, contrary to the definition of $\mathcal{T}$.
		This proves~\ref{it:terminal-exit}.
		
		Every class in an earlier group reaches its chosen root within that
		group, and hence avoids $\mathcal{T}$. For each
		$X\in\mathcal{H}\setminus(\mathcal{T}\cup\{U\})$,
		the definition of $\mathcal{T}$ gives a directed $(X,R_0)$-path
		in $\mathcal{D}[\mathcal{H}]-U$. For $U$, take any directed
		$(U,R_0)$-path in $\mathcal{D}[\mathcal{H}]$, of length zero if
		$U=R_0$. Each chosen path meets $U$ only possibly at its first
		vertex. If it met $\mathcal{T}$, its final segment from that class
		would reach $R_0$ while avoiding $U$, contrary to the definition of
		$\mathcal{T}$. Thus all these paths avoid $\mathcal{T}$, proving
		\ref{it:terminal-avoid}.
		
		For~\ref{it:terminal-delete}, let $V\in\mathcal{T}$.
		The paths constructed for~\ref{it:terminal-avoid} show that every
		class of $\mathcal{H}\setminus\mathcal{T}$ reaches $R_0$ in
		$\mathcal{D}[\mathcal{H}]-V$. Thus the classes of
		$\mathcal{H}\setminus\{V\}$ that cannot reach $R_0$ there form a
		subset of $\mathcal{T}\setminus\{V\}$. If this set were nonempty,
		choosing $V$ in place of $U$ would contradict the minimality of $t$.
		Hence every class of $\mathcal{H}\setminus\{V\}$ reaches $R_0$
		while avoiding $V$. Earlier groups retain their internal paths to
		their chosen roots, so $V$ is terminal.
		
		We next prove~\ref{it:choose-W}. Form an auxiliary digraph on
		$\mathcal{T}$ with an arc $VZ$ if some vertex of $V^*$ has no neighbor
		in $Z$. Suppose that it contains a directed cycle. For each arc $VZ$ of
		the cycle choose such a vertex $y_V\in V^*$, and move every $y_V$ to the
		next class of the cycle simultaneously. Each modified class loses a
		vertex of its nonisolated part and gains a vertex with no neighbor in
		it, which is isolated in the new class. Hence every class keeps its size
		and still induces a forest, and $v_h$ is not moved
		by~\ref{it:terminal-size}. The new partial coloring is therefore
		admissible and has minimum class size $m$.
		
		We show that all old accessible classes remain accessible. The modified
		cycle classes are mutually reachable: each $y_V$ is movable back to the
		modified class of $V$, since that class together with $y_V$ is
		$V\cup\{y_{V'}\}$ for the predecessor $V'$ of $V$ on the cycle, and
		$y_{V'}$ is isolated in $G[V\cup\{y_{V'}\}]$. Let $z$ be a
		representative of an old arc $XZ$ with $X$ not on the cycle and $Z$ on
		it. The modified class $Z'$ of $Z$ is obtained from $Z$ by deleting a
		vertex and adding a vertex $y$ with no neighbor in $Z$. Hence
		$G[Z'\cup\{z\}]$ arises from a subgraph of the forest
		$G[Z\cup\{z\}]$ by adding the vertex $y$, whose only possible
		neighbor is $z$, so $z$ is still movable to $Z'$. Let $z$ be a representative of an
		old arc $ZX$ with $Z$ on the cycle and $X$ not on it. Then $z$ lies in
		one of the modified cycle classes and is still movable to the unchanged
		class $X$. Since the cycle classes are mutually reachable, every old
		directed path to a root therefore yields a directed walk to a root in
		the new digraph; the roots are unchanged because all sizes are. By the
		maximality of $a$, the accessible classes of the new coloring are
		exactly the modified old accessible classes. Each $y_V$ has
		$d_G(y_V,V)\ge1$ neighbors in its old class and none in its new class,
		and no other edge inside a class changes. Hence $\Psi$ decreases by
		$\sum_V d_G(y_V,V)>0$, contradicting the minimality of $\Psi$.
		Consequently the auxiliary digraph is acyclic, and we let $W$ be a sink
		of it. Then every vertex of $W^*$ has a neighbor in every class of
		$\mathcal{T}\setminus\{W\}$, and also in $W$ by the definition of $W^*$.
		This proves~\ref{it:choose-W}.
		
		To prove~\ref{it:two-core}, take $v\in N_G(x,V^*)$ and suppose that $v$
		is movable to an accessible class $Z\ne V$. Since $V$ is terminal
		by~\ref{it:terminal-delete}, $Z$ has a directed path to a root avoiding
		$V$. Insert $v$ into $Z$, move original representatives along this
		path, and replace $v$ by $x$ in $V$. The modified class
		$(V\setminus\{v\})\cup\{x\}$ induces a forest: $x$ has exactly one
		neighbor in $V^*\setminus\{v\}$, and its neighbors in $V\setminus V^*$
		are isolated in $G[V\setminus\{v\}]$ and become leaves. Only the root
		at the end of the path gains a vertex, so the completion observation
		gives a contradiction.
		
		For~\ref{it:two-clique}, suppose that distinct $x,y\in B(v)$ are
		nonadjacent. By~\eqref{eq:B-core}, both neighbors of $x$ in $V$ belong
		to $V^*$, so by~\ref{it:two-core} the vertex $v$ is not movable to any
		other accessible class. Replace $v$ by $x$ in $V$, leave $v$ uncolored,
		and replace the coloring of $B\setminus\{x\}$ by an equitable tree
		$b$-coloring of $G[B]-x$. The new class
		$V'=(V\setminus\{v\})\cup\{x\}$ induces a forest, as in the proof
		of~\ref{it:two-core}. This partial coloring is admissible: the
		multiset of class sizes and the class containing $v_h$ are unchanged,
		and $v\ne v_h$ by~\ref{it:terminal-size}. Since $V$ is terminal, the other old accessible classes still have
		directed paths to roots avoiding $V$. If $V$ was a root, then $V'$ is still a
		root; otherwise the representative of the first arc of an old path from
		$V$ to a root is not $v$, so it lies in $V'$ and $V'$ still has a
		directed path to a root. Thus all $a$ old accessible classes remain
		accessible. But $y$ has exactly one neighbor in $V'$, so the class of
		$y$ in the new coloring is also accessible, contradicting the
		maximality of $a$.
		
		It remains to prove $t\le2b-1$ in~\ref{it:terminal-size}.
		Suppose that $t\ge2b$, and choose a family
		$\mathcal{T}'\subseteq\mathcal{T}$ of exactly $2b$ classes.
		For $x\in B$, let $\nu_x$ count the classes $V\in\mathcal{T}'$
		with $d_G(x,V)=2$. Every other class of $\mathcal{T}'$ contains
		at least three neighbors of $x$, and every class of
		$\mathcal{A}\setminus\mathcal{T}'$ contains at least two,
		by~\eqref{eq:B-core}. Hence
		\[
		\Delta\ge d_G(x,B)+2(a-2b)+2\nu_x+3(2b-\nu_x)
		=d_G(x,B)+2a+2b-\nu_x.
		\]
		Since $\Delta\le2a+2b-1$, we obtain
		$\nu_x\ge d_G(x,B)+1$.
		
		Give each edge $xv$ with $v$ in a class of $\mathcal{T}'$
		and $x\in B(v)$ weight $b/|B(v)|$.
		By~\ref{it:two-clique}, $B(v)$ is a clique, so
		$|B(v)|\le d_G(x,B)+1$ whenever $x\in B(v)$.
		Each of the $\nu_x$ classes supplies two such edges at $x$.
		Thus the total weight at $x$ is at least
		$2b\nu_x/(d_G(x,B)+1)\ge2b$.
		Each vertex in a class of $\mathcal{T}'$ receives total weight
		at most $b$. Summing the weights at the two ends of the edges and
		using~\eqref{eq:sizes}, we obtain
		\[
		2b|B|\le b\sum_{V\in\mathcal{T}'}|V|
		\le2b^2(m+1)<2b|B|.
		\]
		This contradiction completes the proof.
	\end{proof}
	
	\section{Proof of Theorem~\ref{thm:main}}\label{sec:proof}
	
	We prove Theorem~\ref{thm:main} by strong induction on $e(G)$,
	simultaneously for all integers $k\ge1$. It suffices to prove the
	theorem with ordinary degree bound $2k-1$ and exceptional degree bound
	$4k-2$, since $k\ge(\Delta+1)/2$ implies $\Delta\le2k-1$ and hence
	$2\Delta\le4k-2$. Throughout this section we therefore write
	$\Delta=2k-1$ for the ordinary degree \emph{bound}. The assertion holds
	if $e(G)=0$. It also holds if $|V(G)|\le2k$, since an equitable
	partition then has at most two vertices in each class. Suppose that
	$e(G)\ge1$ and $|V(G)|>2k$, that the theorem holds for all graphs
	with fewer edges, and that $G$ has no equitable tree $k$-coloring.
	
	If a vertex has degree greater than $\Delta$, let $v_h$ be that vertex;
	otherwise let $v_h$ be an endpoint of an edge. Choose an edge $v_hz$. By
	induction, $G-v_hz$ has an equitable tree $k$-coloring. Restoring
	$v_hz$ creates a cycle inside a color class, so $v_h$ and $z$ have the
	same color. Uncoloring $z$ gives an admissible partial coloring of
	$G$. Indeed, the class of $v_h$ no longer contains $z$, so every class
	induces a forest in $G$; and since the class sizes in the coloring of
	$G-v_hz$ differ by at most one, after uncoloring $z$ the class of $v_h$
	is a smallest class and increasing the size of any smallest class by one
	gives equitable sizes.
	
	Choose an extremal admissible coloring $\varphi$ as in
	Section~\ref{sec:preliminaries}, and use its notation. For each $y\in B$,
	inequality~\eqref{eq:B-degree} gives $\Delta(G[B]-y)\le2b-1$. Moreover,
	$G[B]-y$ has fewer edges than $G$, since~\eqref{eq:B-core} gives edges
	between $B$ and $A$, none of which belongs to $G[B]-y$. By induction,
	$G[B]-y$ has an equitable tree $b$-coloring. Thus all assumptions of
	Lemma~\ref{lem:structural} hold, and we fix $\mathcal{T}$, $U$, and $W$ as in that lemma. Since $k=a+b$, we have $\Delta=2a+2b-1$.
	
	The classes of $\mathcal{A}$ other than $W$ play two different roles,
	according to whether a vertex of $W$ may be movable to them. Let
	\[
	\mathcal{A}_1=(\mathcal{T}\setminus\{W\})\cup\{U\},
	\qquad \mathcal{A}_2=\mathcal{A}\setminus\mathcal{A}_1.
	\]
	Since $W\in\mathcal{T}$ and $U\notin\mathcal{T}$, these families
	partition $\mathcal{A}$, and
	\[
	|\mathcal{A}_1|=t,\qquad W\in\mathcal{A}_2,\qquad
	\mathcal{A}_2\setminus\{W\}
	=\mathcal{A}\setminus(\mathcal{T}\cup\{U\}),\qquad
	|\mathcal{A}_2\setminus\{W\}|=a-t-1.
	\]
	By Lemma~\ref{lem:structural}\ref{it:terminal-exit}, no vertex of $W$ is
	movable to a class of $\mathcal{A}_2\setminus\{W\}$. We split $W$
	according to the classes to which its vertices are movable:
	\begin{align*}
		W_1&=\{u\in W^*\colon u\text{ is not movable to any class in }
		\mathcal{A}\setminus\{W\}\},\\
		W_2&=W^*\setminus W_1,\qquad W_0=W\setminus W^*,
		\qquad \omega_i=|W_i|\quad(i\in[0,2]).
	\end{align*}
	Thus $|W|=\omega_0+\omega_1+\omega_2$. Since $|W|\le m+1$,
	inequality~\eqref{eq:sizes} gives
	\begin{align}\label{eq:B-size-W}
		|B|\ge b|W|+1.
	\end{align}
	These sets always refer to $\varphi$; in particular, $W^*$ denotes the
	nonisolated part of the old class $W$ even after $W$ is modified.
	
	We now outline the rest of the proof. In Section~\ref{subsec:special},
	a weighted count of the edges between $B$ and $W$ gives a vertex
	$x\in B$ whose neighbors in $W$ are exactly three vertices
	$u,v,w\in W_2$; they lie in one tree component of $G[W]$, and their
	pairwise paths meet at a vertex $u_0\in W_1$. In
	Section~\ref{subsec:counting}, exchanges that move two of $u,v,w$ into
	classes of $\mathcal{A}_1$ give many edges between these classes and
	$W^*$, and hence an upper bound on $e_G(B,W^*)$. A recoloring that
	replaces $u_0$ by $x$ gives a lower bound on $e_G(B,W^*)$, and the two
	bounds contradict each other.
	
	\subsection{Finding a special vertex \texorpdfstring{$x\in B$}{x in B}}
	\label{subsec:special}
	
	In this subsection we show that there is a vertex $x\in B$ such that
	$|N_G(x,W)|= |N_G(x, W_2)| =3$.
	
	For $u\in W_2$, let $\mathcal{M}(u)$ be the set of classes in
	$\mathcal{A}\setminus\{W\}$ to which $u$ is movable; we call them the
	\emph{target classes} of $u$, and write $m_u=|\mathcal{M}(u)|$. By the definition of $W_2$
	and Lemma~\ref{lem:structural}\ref{it:terminal-exit},
	\[
	\emptyset\ne \mathcal{M}(u)\subseteq\mathcal{A}_1,\qquad 1\le m_u\le t.
	\]
	Since no vertex of $W$ is movable to a class of
	$\mathcal{A}_2\setminus\{W\}$, every vertex of $W$ has at least two
	neighbors in each of these classes. Also, $v_h\notin W$ by
	Lemma~\ref{lem:structural}\ref{it:terminal-size}, so every vertex of
	$W$ has degree at most $\Delta=2a+2b-1$. Each $u\in W_1$ has a
	neighbor in $W$ and at least two neighbors in each of the other $a-1$
	accessible classes. Hence
	\begin{align}
		d_G(u,B)\le\Delta-1-2(a-1)
		=2b\quad (u\in W_1).\label{eq:W1-degree}
	\end{align}
	For $u\in W_2$, each of the $t-m_u$ classes in
	$\mathcal{A}_1\setminus \mathcal{M}(u)$ contains at least two neighbors of $u$.
	Each class in $\mathcal{M}(u)\setminus\{U\}$ belongs to $\mathcal{T}$ and thus
	contains at least one neighbor of $u$ by
	Lemma~\ref{lem:structural}\ref{it:choose-W}. Counting also a neighbor
	in $W$, we obtain
	\begin{align}
		d_G(u,B)
		&\le\Delta-1-2(a-t-1)-2(t-m_u)-(m_u-1)\notag\\
		&=\Delta-2a+m_u+2=2b+m_u+1\le2b+t+1\le4b\qquad(u\in W_2).
		\label{eq:W2-degree}
	\end{align}
	For $w_0\in W_0$, using only the classes of
	$\mathcal{A}_2\setminus\{W\}$, we obtain
	\begin{align}
		d_G(w_0,B)
		\le\Delta-2(a-t-1)
		=2b+2t+1
		\le6b-1.
		\label{eq:W0-degree}
	\end{align}
	The last inequalities in~\eqref{eq:W2-degree} and~\eqref{eq:W0-degree}
	use $t\le2b-1$ from Lemma~\ref{lem:structural}\ref{it:terminal-size}.
	
	Give each edge between $B$ and $W_1$ weight $1/2$.
	For $u\in W_2\cup W_0$, give each edge between $u$ and $B$
	weight $b/d_G(u,B)$; such an edge exists only if $d_G(u,B)>0$. Each
	vertex of $W$ receives total weight at most $b$: this follows
	from~\eqref{eq:W1-degree} for $W_1$, and from the definition of the
	weights for $W_2\cup W_0$. The total weight is therefore at most
	$b|W|<|B|$ by~\eqref{eq:B-size-W}. Consequently, there is a vertex
	$x\in B$ such that
	\begin{align}\label{eq:weight}
		\frac12d_G(x,W_1)
		+\sum_{u\in N_G(x,W_2\cup W_0)}\frac{b}{d_G(u,B)}<1.
	\end{align}
	Fix such a vertex $x$.
	
	\begin{claim}\label{clm:tripod}
		There are distinct $u,v,w\in W_2$ such that
		$N_G(x,W^*)=\{u,v,w\}$, and $x$ has at most one neighbor in $W_0$. Moreover, $u,v,w$ are
		pairwise nonadjacent and lie in one component of $G[W]$; the three paths
		in $G[W]$ joining them have a common vertex $u_0\in W_1\setminus\{u,v,w\}$,
		and deleting $u_0$ from $G[W]$ leaves $u,v,w$ in different components.
		Finally,
		\begin{align}\label{eq:tripod-parameters}
			\omega_2\ge3,\qquad
			\tau:=2e(G[W])-\omega_1-\omega_2\ge2.
		\end{align}
	\end{claim}
	
	\begin{proofclaim}
		By~\eqref{eq:W2-degree}, every edge between $x$ and $W_2$ has weight at
		least $b/(4b)=1/4$, and every edge between $x$ and $W_1$ has weight
		$1/2$. By~\eqref{eq:W0-degree}, every edge between $x$ and $W_0$ has
		weight at least $b/(6b-1)>1/6$. By~\eqref{eq:B-core}, $x$ has at least
		two neighbors in $W^*$. If it has exactly two, then both lie in $W_1$
		by Lemma~\ref{lem:structural}\ref{it:two-core}, and their edges to $x$
		have total weight $1/2+1/2=1$. If it has at least four, their edges to
		$x$ have total weight at least $4\cdot(1/4)=1$. If it has exactly three
		and one of them lies in $W_1$, the total weight is at least
		$1/2+1/4+1/4=1$. Each of these possibilities contradicts~\eqref{eq:weight}.
		Thus $x$ has exactly three neighbors in $W^*$, all in $W_2$; call them
		$u,v,w$. If $x$ had two neighbors in $W_0$, its total weight would
		exceed $3/4+1/3>1$. Thus $x$ has at most one neighbor in $W_0$.
		
		If $u,v,w$ lie in three different components of $G[W]$, then $x$ has at
		most one neighbor in each component of $G[W]$ and is movable to $W$,
		contrary to the fact that no vertex of $B$ is movable to an accessible
		class. Suppose that two of $u,v,w$ lie in one component and the third
		lies in another, and let $y$ be one of the first two. Delete $y$ from
		$W$ and insert $x$. Then $x$ has at most one neighbor in each component of
		$G[W\setminus\{y\}]$, so the new class induces a forest. Since
		$y\in W_2$, it is movable to some class $Z\in\mathcal{A}\setminus\{W\}$,
		and since $W$ is terminal by
		Lemma~\ref{lem:structural}\ref{it:terminal-delete}, $Z$ has a directed
		path to a root in $\mathcal{D}-W$. Inserting $y$ into $Z$ and moving
		original representatives along this path changes only the size of the
		root, which grows by one, so the completion observation gives a
		contradiction. The same argument applies if $u,v,w$ lie in one component
		and one of them lies on the path in $G[W]$ between the other two: we
		delete that vertex before inserting $x$.
		
		Hence $u,v,w$ lie in one tree component of $G[W]$, and none of them
		lies on the path between the other two. In a tree, the three paths
		joining pairs of $u,v,w$ then have a unique common vertex $u_0$, and
		$u_0$ is an interior vertex of each of the three paths; in particular,
		$u_0\notin\{u,v,w\}$, and no two of $u,v,w$ are adjacent. Deleting
		$u_0$ leaves $u,v,w$ in different components, and the possible
		neighbor of $x$ in $W_0$ is an isolated vertex; hence replacing $u_0$
		by $x$ in $W$ gives a class that induces a forest. Since $u_0\in W^*$,
		if $u_0$ were not in $W_1$ it would be movable to a class of
		$\mathcal{A}\setminus\{W\}$, and the operation of the preceding
		paragraph, with $u_0$ in place of $y$, would complete the coloring.
		Thus $u_0\in W_1$.
		
		Finally, a nonisolated tree component $H$ of $G[W]$ contributes
		\[
		2e(H)-|V(H)|=2(|V(H)|-1)-|V(H)|=|V(H)|-2\ge0
		\]
		to $2e(G[W])-|W^*|$.
		The component containing $u,v,w,u_0$ has at least four vertices
		and therefore contributes at least two. Since $|W^*|=\omega_1+\omega_2$ and $u,v,w\in W_2$, this proves~\eqref{eq:tripod-parameters}.
	\end{proofclaim}
	
	We record two bounds on $e_G(B,W^*)$ for the remaining counts.
	For the lower bound, let
	\[
	B_0=\{y\in B\colon d_G(y,W^*)=2\}.
	\]
	By~\eqref{eq:B-core}, every vertex of $B\setminus B_0$ has at least
	three neighbors in $W^*$. By
	Lemma~\ref{lem:structural}\ref{it:two-core}, both neighbors in $W^*$ of
	a vertex of $B_0$ belong to $W_1$. Counting these edges and
	using~\eqref{eq:W1-degree}, we obtain
	\begin{equation}\label{eq:B0-basic}
		\begin{aligned}
			3|B|
			&\le e_G(B,W^*)+|B_0|,\\
			|B_0|
			&=\frac12e_G(B_0,W_1)
			\le\frac12\sum_{w'\in W_1}d_G(w',B)
			\le b\omega_1.
		\end{aligned}
	\end{equation}
	
	For the upper bound, every vertex of $W^*$ has degree at most
	$\Delta$ and at least two neighbors in each of the $a-t-1$ classes
	of $\mathcal{A}_2\setminus\{W\}$. The degrees inside $W$ of the
	vertices of $W^*$ sum to $2e(G[W])=\omega_1+\omega_2+\tau$.
	Summing degrees over $W^*$ therefore gives
	\begin{align}
		e_G(B,W^*)
		&\le \bigl(\Delta-2(a-t-1)-1\bigr)(\omega_1+\omega_2)
		-\tau-\sum_{V\in\mathcal{A}_1}e_G(V,W^*)\notag\\
		&=(2b+2t)(\omega_1+\omega_2)
		-\tau-\sum_{V\in\mathcal{A}_1}e_G(V,W^*).
		\label{eq:degree-budget}
	\end{align}
	
	\begin{claim}\label{clm:no-isolate}
		$N_G(x,W_0)=\emptyset$.
	\end{claim}
	
	\begin{proofclaim}
		Suppose, for a contradiction, that $N_G(x,W_0)\ne\emptyset$. By
		Claim~\ref{clm:tripod}, $N_G(x,W_0)=\{w_0\}$ for a single vertex $w_0$,
		and $d_G(x,W)=4$. This fourth neighbor forces two of $u,v,w$
		to have many target classes. We count the edges from these target classes
		to $W^*$ and then compare the upper and lower bounds on $e_G(B,W^*)$.
		
		\medskip
		\noindent\textbf{Step 1: $b\ge2$, and at least two vertices
			$w'\in\{u,v,w\}$ satisfy $m_{w'}\ge b+1$.}
		If $b=1$, then $\Delta=2a+1$ and~\eqref{eq:B-core} gives
		\[
		d_G(x)\ge4+2(a-1)=2a+2>\Delta,
		\]
		a contradiction. Hence $b\ge2$. Suppose that at most one
		$w'\in\{u,v,w\}$ satisfies $m_{w'}\ge b+1$. By~\eqref{eq:W2-degree},
		two of the three vertices then have at most $3b+1$ neighbors in $B$,
		and the third has at most $4b$. Together with~\eqref{eq:W0-degree}, the
		total weight at $x$ is at least
		\[
		\frac{2b}{3b+1}+\frac14+\frac{b}{6b-1}
		=1+\frac{(b-2)(6b-1)+1}{4(3b+1)(6b-1)}>1,
		\]
		where the last inequality follows from $b\ge2$.
		This contradicts~\eqref{eq:weight}.
		
		\medskip
		\noindent\textbf{Step 2: An exchange path and a family of $r\ge b$
			target classes.}
		Since $W$ is terminal, there is a directed path in $\mathcal{D}-W$ from a
		class in $\mathcal{M}(u)\cup \mathcal{M}(v)\cup \mathcal{M}(w)$ to a root; we stop it at its first
		root. Let $V_1$ be the last class of this path that belongs to
		$\mathcal{M}(u)\cup \mathcal{M}(v)\cup \mathcal{M}(w)$, and let
		$\mathcal{P}\colon V_1,V_2,\ldots,V_N$ be the subpath from $V_1$ to the
		root, where $N=1$ is allowed. Relabel $u,v,w$ so that $V_1\in \mathcal{M}(u)$,
		and let
		\[
		\mathcal{R}=(\mathcal{M}(v)\cup \mathcal{M}(w))\setminus\{V_1\},\qquad
		r=|\mathcal{R}|,\qquad
		\mathcal{S}=\mathcal{A}_1\setminus\mathcal{R},
		\]
		and let $R$ and $S$ be the unions of the classes in $\mathcal{R}$ and
		$\mathcal{S}$, respectively. By construction, no class of $\mathcal{R}$
		lies on $\mathcal{P}$, $V_1\in\mathcal{S}$, and $|\mathcal{S}|=t-r\ge1$.
		By Step~1, at least one of $v,w$ has at least $b+1$ target classes, and
		removing $V_1$ deletes at most one of them. Hence $r\ge b$.
		
		\medskip
		\noindent\textbf{Step 3: The bound}
		\begin{align}\label{eq:return-bound}
			e_G(R,W^*)\ge 2r|W|-2b+1+d_G(x,B)-d_G(w_0,R).
		\end{align}
		For $Z\in\mathcal{R}$, choose $y_Z\in\{v,w\}$ movable to $Z$, and let
		\[
		W_Z=(W\setminus\{u,y_Z\})\cup\{x\}.
		\]
		The neighbors of $x$ in $W\setminus\{u,y_Z\}$ are one vertex of
		$W^*$ and the vertex $w_0$, which is isolated in
		$G[W\setminus\{u,y_Z\}]$; hence $G[W_Z]$ is a forest. Consider the operation that moves $u$ to $V_1$, moves
		original representatives along $\mathcal{P}$, moves $y_Z$ to $Z$, and
		replaces $W$ by $W_Z$. All classes still induce forests. Since $Z$ is
		not on $\mathcal{P}$, the only size changes are that $W$ loses one
		vertex, $Z$ gains one, and the root $V_N$ gains one.
		
		First, $|Z|\ge|W|$. Otherwise~\eqref{eq:sizes} gives $|W|=m+1$ and
		$|Z|=m$, so the operation exchanges the sizes of $W$ and $Z$ and
		increases the size of the root by one; the completion observation gives
		a contradiction.
		
		Next, no vertex $z\in Z$ is movable to $W_Z$. Otherwise we perform the
		operation and in addition move $z$ from $Z$ to $W_Z$. Then the sizes of
		$W$ and $Z$ are unchanged and only the root grows, again contradicting
		the completion observation. Hence every $z\in Z$ has at least two
		neighbors in the nonisolated part of $W_Z$. Since the only possible new
		neighbor of an isolated vertex of $G[W]$ is $x$, this nonisolated part
		is contained in
		\[
		(W^*\setminus\{u,y_Z\})\cup\{x,w_0\}.
		\]
		Summing over $z\in Z$ and adding the edges at $u$ and $y_Z$ gives
		\begin{align*}
			e_G(Z,W^*)
			&=e_G(Z,W^*\setminus\{u,y_Z\})+d_G(u,Z)+d_G(y_Z,Z)\\
			&\ge2|Z|-d_G(x,Z)-d_G(w_0,Z)+d_G(u,Z)+d_G(y_Z,Z).
		\end{align*}
		Every class of $\mathcal{R}$ other than $U$ belongs to $\mathcal{T}$, so
		by Lemma~\ref{lem:structural}\ref{it:choose-W} it contains a neighbor
		of $u$ and a neighbor of $y_Z$. Summing over $Z\in\mathcal{R}$ and
		using $|Z|\ge|W|$, we obtain
		\[
		e_G(R,W^*)\ge2r|W|-d_G(x,R)-d_G(w_0,R)+2(r-1),
		\]
		where $r\ge b\ge2$. The vertex $x$ has four neighbors in $W$
		and at least two in each of the $a-r-1$ accessible classes other than
		$W$ outside $\mathcal{R}$. Consequently,
		\[
		d_G(x,R)\le\Delta-d_G(x,B)-4-2(a-r-1)=2b+2r-3-d_G(x,B),
		\]
		and combining the last two inequalities gives~\eqref{eq:return-bound}.
		
		\medskip
		\noindent\textbf{Step 4: The bound}
		\begin{align}
			e_G(S,W^*)\ge2(t-r)\omega_1+(t-r-1)\omega_2+2(t-r-1).
			\label{eq:S-degree}
		\end{align}
		Every vertex of $W_1$ has at least two neighbors in each of the
		$t-r$ classes of $\mathcal{S}$. Since $\mathcal{M}(v)\cup \mathcal{M}(w)\subseteq\mathcal{R}\cup\{V_1\}$, neither $v$ nor $w$ is movable to a class of
		$\mathcal{S}\setminus\{V_1\}$, so each of them has at least $2(t-r-1)$
		neighbors in $S$. Each of the other $\omega_2-2$ vertices of $W_2$ has
		a neighbor in every class of $\mathcal{S}\setminus\{U\}$ by
		Lemma~\ref{lem:structural}\ref{it:choose-W}, and there are at least
		$t-r-1$ such classes. Consequently,
		\[
		e_G(S,W^*)\ge2(t-r)\omega_1+4(t-r-1)+(t-r-1)(\omega_2-2),
		\]
		which is~\eqref{eq:S-degree}.
		
		\medskip
		\noindent\textbf{Step 5: The contradiction.}
		The families $\mathcal{R}$ and $\mathcal{S}$ partition
		$\mathcal{A}_1$. Applying~\eqref{eq:degree-budget},
		\eqref{eq:return-bound}, and~\eqref{eq:S-degree}, we obtain
		\begin{align*}
			e_G(B,W^*)&\le(2b+2t)(\omega_1+\omega_2)
			-\tau-e_G(R,W^*)-e_G(S,W^*)\\
			&\le2b\omega_1+(2b+t+1-r)\omega_2-2r\omega_0\\
			&\quad+2b-2t+1+2r-d_G(x,B)+d_G(w_0,R)-\tau.
		\end{align*}
		On the other hand, \eqref{eq:B-size-W} and~\eqref{eq:B0-basic} give
		\begin{align}\label{eq:isolate-count}
			3b|W|+3\le3|B|\le e_G(B,W^*)+b\omega_1.
		\end{align}
		Substituting the upper bound and using
		$|W|=\omega_0+\omega_1+\omega_2$, we obtain
		\begin{multline}\label{eq:isolate-final}
		 	(2b-t-1)(\omega_2-2)+5b\omega_0
			+(r-b)(\omega_2+2\omega_0-2)
			\le d_G(w_0,R)-d_G(x,B)-\tau.
		\end{multline}
		The last term on the left is nonnegative, since $r\ge b$,
		$\omega_2\ge3$, and $\omega_0\ge1$.
		
		The edge $xw_0$ has weight $b/d_G(w_0,B)<1$ by~\eqref{eq:weight}.
		Since degrees are integers, $d_G(w_0,B)\ge b+1$. The classes in
		$\mathcal{A}_2\setminus\{W\}$ contain at least $2(a-t-1)$ neighbors of
		$w_0$, none of which lies in $R\cup B$. Hence
		\[
		d_G(w_0,R)
		\le\Delta-d_G(w_0,B)-2(a-t-1)\le b+2t.
		\]
		Substituting this bound into~\eqref{eq:isolate-final},
		discarding the nonnegative last term on the left, and rearranging gives
		\[
		0\ge(2b-t-1)\omega_2+5b(\omega_0-1)+2+d_G(x,B)+\tau
		\ge2+\tau>0,
		\]
		where the second inequality uses $t\le2b-1$ and
		$\omega_0\ge1$. This contradiction proves the claim.
	\end{proofclaim}
	
	Claims~\ref{clm:tripod} and~\ref{clm:no-isolate} give
	$N_G(x,W)=\{u,v,w\}\subseteq W_2$, so
	\eqref{eq:weight} becomes
	\begin{align}\label{eq:deficiency}
		\frac{b}{d_G(u,B)}+\frac{b}{d_G(v,B)}+\frac{b}{d_G(w,B)}<1.
	\end{align}
	We fix $x$ and $u_0$ for the rest of the proof. The labeling of the
	three neighbors of $x$ in $W$ will be chosen in
	Section~\ref{subsec:counting}, and~\eqref{eq:deficiency} is symmetric
	in them.
	
	\subsection{The counting argument}\label{subsec:counting}
	
	In this subsection we complete the proof by comparing an upper and a
	lower bound on $e_G(B,W^*)$. Each of $u,v,w$ has at most
	$2b+t+1$ neighbors in $B$ by~\eqref{eq:W2-degree}, so
	\eqref{eq:deficiency} gives $3b/(2b+t+1)<1$ and hence $t\ge b$.
	Set $q=t+1-b$. Since $t\le2b-1$, we have $1\le q\le b$.
	The upper bound needs two of the
	three neighbors of $x$ in $W$ whose target classes, together with $U$
	if necessary, form a family of at least $q$ classes. For each class $Z$
	of this family, the exchanges below give a lower bound on $e_G(Z,W^*)$.
	
	We first describe the exchanges. Unlike in Step~2 of the proof of
	Claim~\ref{clm:no-isolate}, we prescribe in advance which neighbor of
	$x$ is moved along a path to a root.
	Let $u$ be any one of the three neighbors of $x$ in $W$, and let $v$
	and $w$ be the other two; the labeling is fixed in Cases~1 and~2 below.
	Since $W$ is terminal, there is a directed path in $\mathcal{D}-W$ from
	a class in $\mathcal{M}(u)$ to a root; we stop it at its first root and write it as
	$V_1,V_2,\ldots,V_N$, so that $V_1\in \mathcal{M}(u)$ and $V_N$ is the only root on
	it. Let $\ell$ be the largest index such that $V_\ell$ belongs to
	$\mathcal{M}(u)\cup \mathcal{M}(v)\cup \mathcal{M}(w)$. If $u$ is movable to $V_\ell$, we discard
	$V_1,\ldots,V_{\ell-1}$ and renumber the remaining classes, so that
	$\ell=1$. Otherwise, interchange $v$ and $w$ if necessary so that $v$ is
	movable to $V_\ell$. In both cases we write the resulting path as
	\[
	\mathcal{P}\colon V_1,V_2,\ldots,V_N.
	\]
	Thus $u$ is movable to $V_1$; if $\ell>1$, then $v$ is movable to $V_\ell$ and
	$u$ is not. No class after $V_\ell$ is a target class of $u$, $v$, or $w$.
	Define
	\begin{align}\label{eq:general-R}
		\mathcal{R}=(\mathcal{M}(v)\cup \mathcal{M}(w))\setminus\{V_\ell\},
	\end{align}
	and let
	\[
	r=|\mathcal{R}|,\qquad
	\mathcal{S}=\mathcal{A}_1\setminus\mathcal{R}.
	\]
	The class $V_\ell$ belongs to $\mathcal{S}$, so $t-r\ge1$.
	When $\ell=1$, every class of $\mathcal{R}$
	lies off $\mathcal{P}$. When $\ell>1$, a class of $\mathcal{R}$ on
	$\mathcal{P}$ is $V_i$ for some $i\in[1,\ell-1]$.
	
	For each $j\in[1,N-1]$, choose an original representative
	$z_j\in V_j$ movable to $V_{j+1}$.
	For each $Z\in\mathcal{R}$ off $\mathcal{P}$, choose
	$y_Z\in\{v,w\}$ movable to $Z$.
	For each $Z\in\mathcal{R}$ on $\mathcal{P}$, let $y_Z=v$; this choice is
	used in an exchange that moves $v$ to $V_\ell$. In both cases let
	\[
	W_Z=(W\setminus\{u,y_Z\})\cup\{x\}.
	\]
	
	The next claim supplies the local edge bounds for the classes of
	$\mathcal{R}$.
	
	\Needspace{12\baselineskip}
	\begin{claim}\label{lem:path-properties}
		For every $Z\in\mathcal{R}$, the following hold.
		\begin{enumerate}[label=\textup{(\roman*)}]
			\item\label{it:path-size}
			$|Z|\ge|W|$.
			\item\label{it:path-nonmovable}
			The graph $G[W_Z]$ is a forest,
			and no vertex of $Z$ is movable to $W_Z$.
			\item\label{it:path-incidence}
			\begin{equation}\label{eq:path-local}
				e_G(Z,W^*)\ge2|Z|-d_G(x,Z)+d_G(u,Z)+d_G(y_Z,Z).
			\end{equation}
		\end{enumerate}
	\end{claim}
	
	\begin{proofclaim}
		For every $Z\in\mathcal{R}$, the set $W_Z$ is obtained from $W$
		by deleting two of the three neighbors of $x$ and inserting $x$.
		Thus $x$ has exactly one neighbor in $W\setminus\{u,y_Z\}$,
		and $G[W_Z]$ is a forest.
		
		Suppose first that $Z$ is not on $\mathcal{P}$.
		Move $u$ to $V_1$, move $z_j$ to $V_{j+1}$ for all
		$j\in[1,N-1]$, move $y_Z$ to $Z$, and replace $W$ by $W_Z$.
		If some $z\in Z$ is movable to $W_Z$, also move $z$ from $Z$
		to $W_Z$. Each changed class other than $W$ gains a vertex
		movable to its original forest and loses at most one original
		vertex, so all classes still induce forests. The sizes of $W$
		and $Z$ are unchanged, and only the root $V_N$ gains a vertex.
		The completion observation gives a contradiction.
		Hence no vertex of $Z$ is movable to $W_Z$.
		If $|Z|<|W|$, then~\eqref{eq:sizes} gives $|Z|=m$ and
		$|W|=m+1$. Performing the same operation without moving any $z$
		exchanges the sizes of $W$ and $Z$, while $V_N$ gains one
		vertex. This also completes the coloring, so $|Z|\ge|W|$.
		
		Now suppose that $Z=V_i$ lies on $\mathcal{P}$.
		Then $\ell>1$, $i\in[1,\ell-1]$, and $y_Z=v$.
		Suppose that a vertex $z\in V_i$ is movable to $W_Z$.
		Move $u$ to $V_1$, move $z_j$ to $V_{j+1}$ for
		$j\in[1,i-1]$, and remove $z$ from $V_i$.
		Independently, move $v$ to $V_\ell$ and move $z_j$ to $V_{j+1}$
		for $j\in[\ell,N-1]$. Replace $W$ by $W_Z\cup\{z\}$. The two subpaths $V_1\cdots V_i$ and
		$V_\ell\cdots V_N$ are vertex-disjoint, and the classes between them are
		unchanged; an empty index interval means that no such move is made.
		If $i=1$, the first class simply exchanges $z$ for $u$;
		if $\ell=N$, the root simply receives $v$.
		Every changed class still induces a forest: the classes on the two
		subpaths each receive a vertex movable to their original forest
		and lose at most one original vertex, and $z$ is movable to $W_Z$. All class sizes except that of $V_N$
		are unchanged, and $V_N$ gains one vertex. The completion
		observation gives a contradiction. Thus no vertex of $Z$ is
		movable to $W_Z$.
		Since $i<\ell\le N$ and the path stops at its first root, $Z$ is not a
		root, and $|Z|=m+1\ge|W|$.
		This proves~\ref{it:path-size} and~\ref{it:path-nonmovable}.
		
		Every isolated vertex of $G[W]$ is still isolated in $G[W_Z]$, because
		$N_G(x,W_0)=\emptyset$. Hence the nonisolated part of $W_Z$ is
		contained in $(W^*\setminus\{u,y_Z\})\cup\{x\}$.
		By~\ref{it:path-nonmovable}, each vertex of $Z$ has at least
		two neighbors in this set. Summing over $Z$ gives
		\begin{align*}
			e_G(Z,W^*)
			&=e_G(Z,W^*\setminus\{u,y_Z\})+d_G(u,Z)+d_G(y_Z,Z)\\
			&\ge2|Z|-d_G(x,Z)+d_G(u,Z)+d_G(y_Z,Z),
		\end{align*}
		which proves~\eqref{eq:path-local}.
	\end{proofclaim}
	
	We now choose the labeling of $u,v,w$. The two cases below differ only
	in whether $U$ must be added to $\mathcal{R}$, which we record by an
	indicator $\mu\in\{0,1\}$: we set $\mu=1$ if $U$ is added and $\mu=0$
	otherwise.
	
	\medskip
	\noindent\textbf{Case 1: The sets of target classes of some two of
		$u,v,w$ have union of size at least $q+1$.}
	Label these two vertices $v,w$ and apply the preceding path
	construction with the remaining vertex as $u$. The construction may
	interchange $v$ and $w$, but it does not change the union of their sets
	of target classes. Deleting $V_\ell$ removes at most one class, so
	\[
	r=|(\mathcal{M}(v)\cup \mathcal{M}(w))\setminus\{V_\ell\}|\ge q.
	\]
	In this case we set $\mu=0$.
	
	\medskip
	\noindent\textbf{Case 2: The sets of target classes of any two of
		$u,v,w$ have union of size at most $q$.}
	Then $m_u,m_v,m_w\le q$. To use~\eqref{eq:deficiency}, we record
	how far each degree into $B$ is below the upper bound
	in~\eqref{eq:W2-degree}. For $w'\in\{u,v,w\}$, let
	\[
	s_{w'}=2b+m_{w'}+1-d_G(w',B),
	\]
	which is nonnegative by~\eqref{eq:W2-degree}. We need the following
	refinement of~\eqref{eq:W2-degree}:
	\begin{align}\label{eq:U-surplus}
		s_{w'}\ge1\quad\text{if } U\notin \mathcal{M}(w'),\qquad
		s_{w'}\ge d_G(w',U)\quad\text{if } U\in \mathcal{M}(w').
	\end{align}
	To see this, recall the lower bounds used in the proof
	of~\eqref{eq:W2-degree}: $w'$ has at least one neighbor in $W$, at
	least two in each class of $\mathcal{A}_2\setminus\{W\}$ and of
	$\mathcal{A}_1\setminus \mathcal{M}(w')$, and at least one in each class of
	$\mathcal{M}(w')\setminus\{U\}$. If $U\notin \mathcal{M}(w')$, then
	$|\mathcal{M}(w')\setminus\{U\}|=m_{w'}$, so
	\[
	d_G(w',A)\ge1+2(a-t-1)+2(t-m_{w'})+m_{w'}=2a-m_{w'}-1.
	\]
	If $U\in \mathcal{M}(w')$, then adding the $d_G(w',U)$ neighbors of $w'$ in $U$
	gives $d_G(w',A)\ge2a-m_{w'}-2+d_G(w',U)$. Since
	$d_G(w',A)+d_G(w',B)\le\Delta=2a+2b-1$, both cases of~\eqref{eq:U-surplus}
	follow. In particular, $s_{w'}=0$ implies $U\in \mathcal{M}(w')$ and
	$d_G(w',U)=0$.
	
	Each of $u,v,w$ is adjacent to $x\in B$, so the three degrees in
	\eqref{eq:deficiency} are positive. The Cauchy--Schwarz inequality
	and~\eqref{eq:deficiency} give
	\begin{align*}
		9b
		&\le
		\Bigl(\sum_{w'\in\{u,v,w\}}d_G(w',B)\Bigr)
		\Bigl(\sum_{w'\in\{u,v,w\}}\frac{b}{d_G(w',B)}\Bigr)\\
		&<\sum_{w'\in\{u,v,w\}}d_G(w',B).
	\end{align*}
	By integrality, the sum of these degrees is at least $9b+1$.
	Substituting $d_G(w',B)=2b+m_{w'}+1-s_{w'}$ gives
	\begin{align}\label{eq:surplus-sum}
		\sum_{w'\in\{u,v,w\}}(b-m_{w'}+s_{w'})\le2.
	\end{align}
	
	Each integer $b-m_{w'}+s_{w'}$ is nonnegative, since
	$m_{w'}\le q\le b$. Their sum is at most two
	by~\eqref{eq:surplus-sum}, so we may label one vertex $w$ with
	$m_w=b$ and $s_w=0$. Thus $q=b$, and~\eqref{eq:U-surplus} gives
	$U\in\mathcal{M}(w)$ and $d_G(w,U)=0$.
	Every other target set is contained in $\mathcal{M}(w)$, since
	its union with $\mathcal{M}(w)$ has size at most $b$.
	
	At least one of the two remaining vertices is movable to $U$.
	Otherwise, each remaining vertex $w'$ satisfies
	$m_{w'}\le b-1$ and $s_{w'}\ge1$, so their contributions
	to~\eqref{eq:surplus-sum} sum to at least four, a contradiction. Call such a vertex $u$
	and the other $v$. Then $u,w$ are movable to $U$, and
	$\mathcal{M}(v)\cup\mathcal{M}(w)=\mathcal{M}(w)$ has size $b$.
	For the path construction we use a directed path from $U$ to a root
	that avoids $\mathcal{T}$, which exists by
	Lemma~\ref{lem:structural}\ref{it:terminal-avoid}, stopped at its first root. All target classes of $u$, $v$, and $w$ lie
	in $\mathcal{A}_1=(\mathcal{T}\setminus\{W\})\cup\{U\}$, so $U$ is the
	only target class on this path, and the construction gives
	$V_1=V_\ell=U$. As
	$U\in \mathcal{M}(w)$, we obtain
	\begin{align}\label{eq:small-union}
		\mathcal{R}=(\mathcal{M}(v)\cup \mathcal{M}(w))\setminus\{U\},\qquad
		r=q-1=b-1,\qquad U\notin\mathcal{R}.
	\end{align}
	We shall also count the edges between $U$ and $W^*$, and we set
	$\mu=1$.
	
	The graph $G[U\cup\{u\}]$ is a forest because $u$ is movable
	to $U$. The vertex $w$ has no neighbor in $U$ and is not adjacent
	to $u$ by Claim~\ref{clm:tripod}, so it is isolated in
	$G[U\cup\{u,w\}]$. Thus this graph is also a forest.
	
	In the next exchange, the vertex returned from $U$ to $W$ must be
	distinct from $z_1$ when $N\ge2$, where recall that $z_1$ was chosen to be the representative of  the arc $V_1V_2$.
	Accordingly, let $U'=U$ if $N=1$,
	and let $U'=U\setminus\{z_1\}$ otherwise.
	The path stops at its first root, so $|U|=m$ when $N=1$ and
	$|U|=m+1$ otherwise. Thus $|U'|=m\ge|W|-1$ by~\eqref{eq:sizes}.
	Let
	\[
	W_U=(W\setminus\{u,w\})\cup\{x\}.
	\]
	The graph $G[W_U]$ is a forest, since $x$ has exactly one neighbor
	in $W\setminus\{u,w\}$. No vertex $z\in U'$ is movable to $W_U$.
	Otherwise, move $u$ and $w$ to $U$, move $z$ to $W_U$, and move the
	original representatives along $\mathcal{P}$. The new class of $U$ is
	contained in $U\cup\{u,w\}$ and therefore induces a forest, the class
	$W_U\cup\{z\}$ induces a forest because $z$ is movable to $W_U$, and every other
	class of $\mathcal{P}$ receives a vertex movable to it and loses at most
	one vertex.
	When $N\ge2$, $U$ loses $z,z_1$ and gains $u,w$;
	when $N=1$, $U$ is the root and gains one vertex in total.
	The class $W$ keeps its size, and only the root gains a vertex.
	The completion observation gives a contradiction.
	
	Since $N_G(x,W_0)=\emptyset$, the nonisolated part of $W_U$ is
	contained in $(W^*\setminus\{u,w\})\cup\{x\}$.
	Every vertex of $U'$ therefore has at least two neighbors in
	$(W^*\setminus\{u,w\})\cup\{x\}$. Summing over $U'$ and then
	adding the remaining edges between $U$ and $W^*$ gives
	\begin{align}
		e_G(U,W^*)
		&\ge2|U'|-d_G(x,U')+d_G(u,U')+d_G(w,U')
		+e_G(U\setminus U',W^*)\notag\\
		&\ge2(|W|-1)-d_G(x,U)+d_G(u,U)+d_G(w,U).
		\label{eq:U-return}
	\end{align}
	The last inequality uses $|U'|\ge|W|-1$, $d_G(x,U')\le d_G(x,U)$,
	and the fact that $e_G(U\setminus U',W^*)$ includes all edges
	from $U\setminus U'$ to $u$ and $w$.
	
	\medskip
	We now treat both cases together. Define
	\[
	(\mathcal{R}_\mu,\mathcal{S}_\mu)=
	\begin{cases}
		(\mathcal{R},\mathcal{S}),&\mu=0,\\
		(\mathcal{R}\cup\{U\},\mathcal{S}\setminus\{U\}),&\mu=1,
	\end{cases}
	\]
	and let $R_\mu$ and $S_\mu$ be the unions of the
	classes in these two families. Then
	\[
	|\mathcal{R}_\mu|=r+\mu\ge q,\qquad
	|\mathcal{S}_\mu|=t-r-\mu.
	\]
	When $\mu=1$, equality holds in the first inequality and
	$U\notin\mathcal{S}_\mu$.
	
	For $\mu=1$, set $y_U=w$. Summing~\eqref{eq:path-local}, using
	Claim~\ref{lem:path-properties}\ref{it:path-size}, and adding
	\eqref{eq:U-return} when $\mu=1$ gives
	\begin{align*}
		e_G(R_\mu,W^*)
		&\ge2(r+\mu)|W|-2\mu-d_G(x,R_\mu)\\
		&\quad+\sum_{Z\in\mathcal{R}_\mu}
		\bigl(d_G(u,Z)+d_G(y_Z,Z)\bigr).
	\end{align*}
	Every class of $\mathcal{R}_\mu$ other than $U$ belongs to
	$\mathcal{T}$, so Lemma~\ref{lem:structural}\ref{it:choose-W}
	gives $d_G(u,Z)+d_G(y_Z,Z)\ge2$ for each such class.
	The last sum is therefore at least $2(r+\mu-1)$.
	The vertex $x$ has three neighbors in $W$ and at least two in each
	of the $a-r-\mu-1$ accessible classes outside
	$\mathcal{R}_\mu\cup\{W\}$. Hence
	\[
	d_G(x,R_\mu)
	\le\Delta-d_G(x,B)-3-2(a-r-\mu-1)
	=2b+2r+2\mu-2-d_G(x,B).
	\]
	Substituting these two bounds yields
	\begin{align}\label{eq:combined-return}
		e_G(R_\mu,W^*)
		\ge2(r+\mu)|W|-2b-2\mu+d_G(x,B).
	\end{align}
	
	We next count the edges between $S_\mu$ and $W^*$.
	When $\mu=0$, the only possible target class of $v$ or $w$ in
	$\mathcal{S}_\mu$ is $V_\ell$, by~\eqref{eq:general-R}.
	When $\mu=1$, we have $V_\ell=U\in\mathcal{R}_\mu$, so neither
	vertex is movable to any class of $\mathcal{S}_\mu$.
	Thus each of $v,w$ has at least
	$2(|\mathcal{S}_\mu|-1+\mu)=2(t-r-1)$ neighbors in $S_\mu$.
	All classes of $\mathcal{S}_\mu$ except possibly $U$ belong to
	$\mathcal{T}$, and $U\notin\mathcal{S}_\mu$ when $\mu=1$.
	By Lemma~\ref{lem:structural}\ref{it:choose-W}, each of the other
	$\omega_2-2$ vertices of $W_2$ therefore has at least
	$|\mathcal{S}_\mu|-1+\mu=t-r-1$ neighbors in $S_\mu$.
	Every vertex of $W_1$ has at least two neighbors in each class
	of $\mathcal{S}_\mu$. Summing these contributions gives
	\begin{align}
		e_G(S_\mu,W^*)
		&\ge2(t-r-\mu)\omega_1+4(t-r-1)
		+(t-r-1)(\omega_2-2)\notag\\
		&=2(t-r-\mu)\omega_1+(t-r-1)(\omega_2+2).
		\label{eq:remaining-edges}
	\end{align}
	Since $\mathcal{R}_\mu$ and $\mathcal{S}_\mu$ partition
	$\mathcal{A}_1$, the upper bound~\eqref{eq:degree-budget}
	and~\eqref{eq:remaining-edges} give
	\begin{align}
		e_G(B,W^*)
		&\le(2b+2t)(\omega_1+\omega_2)-\tau
		-e_G(R_\mu,W^*)-e_G(S_\mu,W^*)\notag\\
		&\le(2b+2r+2\mu)\omega_1
		+(2b+t+r+1)\omega_2\notag\\
		&\quad-2(t-r-1)-\tau
		-e_G(R_\mu,W^*).
		\label{eq:B-upper}
	\end{align}
	For the lower bound, we refine the bound $|B_0|\le b\omega_1$
	from~\eqref{eq:B0-basic}, using a recoloring that replaces $u_0$ by $x$.
	
	\begin{claim}\label{clm:B0-refined}
		We have
		\begin{align}\label{eq:B0-refined}
			|B_0|-d_G(x,B)\le b(\omega_1-1).
		\end{align}
	\end{claim}
	
	\begin{proofclaim}
		Replace $u_0$ by $x$ in $W$, leave $u_0$ uncolored, and replace the
		coloring of $B\setminus\{x\}$ by an equitable tree $b$-coloring of
		$G[B]-x$. The modified class $W'=(W\setminus\{u_0\})\cup\{x\}$ induces a
		forest, since deleting $u_0$ separates $u,v,w$ and $x$ has no other
		neighbors in $W$. Since $v_h\notin W$ by
		Lemma~\ref{lem:structural}\ref{it:terminal-size}, the multiset of class
		sizes and the class containing $v_h$ are unchanged, so the new partial coloring is
		admissible. Since $W$ is terminal, the other old accessible classes
		still have directed paths to roots avoiding $W$. If $W$ was a root,
		then $W'$ is a root. Otherwise the representative of the first arc of an
		old path from $W$ to a root is not $u_0$, since $u_0\in W_1$; it
		therefore lies in $W'$, and $W'$ still has a directed path to a root.
		Thus all $a$ old accessible classes remain accessible.
		
		Suppose that $y\in B_0\cap N_G(u_0)$ and $xy\notin E(G)$. Every isolated
		vertex of $G[W]$ is still isolated in $G[W']$ because
		$N_G(x,W_0)=\emptyset$. Both neighbors of $y$ in $W^*$ lie in $W_1$,
		and one of them is $u_0$, so $y$ has exactly one neighbor in
		$W^*\setminus\{u_0\}$; it is not adjacent to $x$, and its other
		neighbors in $W'$ lie in $W_0$ and are isolated in $G[W']$. Hence $y$ is movable to
		$W'$. Since $x\notin B_0$, the vertex $y$ is colored in the new
		coloring of $B\setminus\{x\}$, and its class would be an additional
		accessible class, contradicting the maximality of $a$. Consequently,
		\[
		N_G(u_0,B_0)\subseteq N_G(x,B),\qquad
		|N_G(u_0,B_0)|\le d_G(x,B).
		\]
		After excluding at most $d_G(x,B)$ vertices of $B_0$
		adjacent to $u_0$, every remaining vertex has two neighbors in
		$W_1\setminus\{u_0\}$. Counting these edges
		and using~\eqref{eq:W1-degree}, we obtain
		\[
		2\bigl(|B_0|-d_G(x,B)\bigr)
		\le\sum_{w'\in W_1\setminus\{u_0\}}d_G(w',B)
		\le2b(\omega_1-1),
		\]
		which proves~\eqref{eq:B0-refined}.
	\end{proofclaim}
	
	Combining~\eqref{eq:B-size-W}, \eqref{eq:B0-basic}, and
	\eqref{eq:B0-refined} gives
	\begin{align}\label{eq:B-lower}
		3b|W|+3
		&\le3|B|\le e_G(B,W^*)+|B_0|\notag\\
		&\le e_G(B,W^*)+d_G(x,B)+b(\omega_1-1).
	\end{align}
	Substituting~\eqref{eq:combined-return} into~\eqref{eq:B-upper}
	and comparing with~\eqref{eq:B-lower}, we get
	\begin{align*}
		3b|W|+3
		&\le(2b+2r+2\mu)\omega_1
		+(2b+t+r+1)\omega_2+b(\omega_1-1)\\
		&\quad-2(t-r-1)-\tau
		-2(r+\mu)|W|+2b+2\mu.
	\end{align*}
	Using $|W|=\omega_0+\omega_1+\omega_2$ and $t=q+b-1$,
	this rearranges to
	\begin{align*}
		b-1+(r+2\mu-q)(\omega_2-2)
		+(3b+2r+2\mu)\omega_0
		+\tau\le-2\mu.
	\end{align*}
	Since $b\ge1$, $r+2\mu\ge q$, $\omega_2\ge3$, and
	$\omega_0\ge0$, the left side is at least $\tau\ge2$,
	whereas the right side is nonpositive.
	This contradiction completes the induction and
	the proof of Theorem~\ref{thm:main}.\qed
	
	\section*{Statement on the use of AI}
	
	The authors worked on Conjecture~\ref{conj:tree} from August 2025 to
	February 2026. During this period they found a proof attempt that
	failed, and obtained a partial result, which was posted on
	arXiv~\cite{GLS}. The authors later gave the failed proof, together
	with their directions, to ChatGPT 6 Astra, which repaired
	it. The new ingredient is the use of the Cauchy--Schwarz inequality in
	the treatment of the special vertex found in the set $B$ in
	Section~\ref{sec:proof}. Claude Fable 5.2, under the direction of the
	authors, was used to proofread and revise the manuscript prepared by the
	authors. The authors take full responsibility for the content of this
	paper.
	
\section*{Acknowledgments}

We thank Allan Lo of the University of Birmingham for discussing this problem with us and for sharing ideas that helped us complete the paper.


After completing the revision in this version, we became aware of the recent preprint of Niu and Zhang~\cite{NZ2026}, which independently proves the equitable vertex arboricity conjecture. The present proof was obtained independently in September 2026, and the manuscript has since undergone substantial revision before its present submission. The two proofs were developed independently.

	\bibliographystyle{abbrv}
	\bibliography{eq}
	
\end{document}